\documentclass[runningheads,envcountsame,orivec,a4paper]{llncs}

\usepackage[T1]{fontenc}
\usepackage[utf8]{inputenc}
\usepackage{lmodern}
\usepackage[english]{babel}
\usepackage{amsmath,amssymb,mathtools}
\usepackage{graphicx}
\usepackage{tikz}
\usetikzlibrary{arrows,positioning,calc}
\usepackage[hidelinks]{hyperref}
\hypersetup{
  pdftitle={A Graph-Theoretic Method for Pattern-Counting Problems in Words II},
  pdfauthor={Shuo Li and Yuan Song},
  pdfsubject={Squares, AXA-factors and palindromes in words},
  pdfkeywords={combinatorics on words, Rauzy graphs, squares, palindromes}
}
\DeclareMathOperator{\Alphabet}{Alph}
\DeclareMathOperator{\Fac}{Fac}
\newcommand{\fac}{\Fac}
\DeclareMathOperator{\Class}{Class}
\DeclareMathOperator{\Pal}{Pal}
\DeclareMathOperator{\Prim}{Prim}
\DeclareMathOperator{\Sq}{Sq}
\DeclareMathOperator{\Power}{Power}
\DeclareMathOperator{\pal}{pal}
\DeclareMathOperator{\Indep}{Indep}
\DeclareMathOperator{\rootword}{root}
\DeclareMathOperator{\AXA}{AXA}
\newcommand{\N}{\mathbb N}
\newcommand{\Q}{\mathbb Q}

\title{A Graph-Theoretic Method for Pattern-Counting Problems in Words II}
\titlerunning{Graph-Theoretic Pattern Counting in Words II}
\toctitle{A Graph-Theoretic Method for Pattern-Counting Problems in Words II}
\authorrunning{Shuo Li, Yuan Song}
\tocauthor{Shuo Li, Yuan Song}
\author{Shuo Li\inst{1} \and Yuan Song\inst{2}}
\institute{Hangzhou International Innovation Institute of Beihang University, \\
Sino-French Laboratory for Mathematics\\
\email{shuoli@buaa.edu.cn}
\and
LMIB-School of Mathematical Sciences, Beihang University, Beijing\\
\email{yuan.song@buaa.edu.cn}}

\begin{document}
\maketitle

\begin{abstract}
We apply the graph-theoretic method of our previous article to obtain
three further results on pattern counting. Let $w$ be a finite word
of length $n\ge1$. We first prove that the number $\Sq(w)$ of distinct
squares in $w$ satisfies $\Sq(w)\le n-\frac12\sqrt n+5$. We then
consider the number $\AXA(w)$ of distinct factors of the form $axa$,
where $a$ is a nonempty word and $x$ is a letter. We prove that
$\AXA(w)\le n-\log n/(17\log\log n)$ for $n\ge16$.
Finally, let $\Pal([w])$ be the number of distinct nonempty palindromes
occurring in the conjugates of $w$. We prove that
$\Pal([w])\le\lfloor5n/3\rfloor-2$ for $n\ge11$.
This bound is sharp for every such $n$ and answers a question
asked by Simpson in 2014.
\end{abstract}

\section{Introduction}\label{sec:introduction}

In our previous article~\cite{LiSongSubmitted}, we used Rauzy graphs
and reflective Rauzy graphs to count squares in circular words,
rational powers and palindromes. In the present article, we apply
the same method to obtain three further results.

Our first result concerns the number of squares in finite words.
A square is a word of the form $uu$, where $u$ is nonempty.
The study of the number of distinct squares in a finite word was
initiated by Fraenkel and Simpson~\cite{FraenkelSimpson}.
Let $w$ be a word of length $n\ge1$, and let $\Sq(w)$ be the number of distinct
squares in $w$. Fraenkel and Simpson proved that $\Sq(w)\le2n$ and
conjectured that $\Sq(w)\le n$. After a series of improvements
of the upper bound~\cite{Ilie,Lam,Deza,Thierry}, Brlek and the first
author proved this conjecture in~\cite{BL25}.
They also proved in~\cite{BrlekLiWords2023} that
\[
 \Sq(w)\le n-c\log n
\]
for some absolute constant $c>0$ and all sufficiently large $n$.
In particular, $n-\Sq(w)$ tends to infinity with $n$.
Based on computations for binary words, they conjectured the
sharper upper bound
\[
 \Sq(w)\le\left\lceil n+1-\sqrt n-\log_2(\sqrt n)\right\rceil.
\]
Here we prove
\[
 \Sq(w)\le n-\tfrac12\sqrt n+5.
\]

Our second result concerns factors of the form $axa$, where $a$ is
a nonempty word and $x$ is a single letter. Let $\AXA(w)$ be the
number of distinct such factors in $w$. The word $axa$ is obtained
from the square $(ax)^2$ by deleting its last letter. Applying the
method of~\cite{BL25} to these factors gives $\AXA(w)\le |w|$,
by assigning them distinct quasi-small circuits; see
Lemma~\ref{lem:axa-budget}.
We prove that $|w|-\AXA(w)$ tends to infinity with $|w|$.
More precisely, for $n\ge16$,
\[
 \AXA(w)\le n-\frac{\log n}{17\log\log n}.
\]

Our third result concerns palindromes in circular words.
Let $[w]$ denote the conjugacy class of $w$. We write $\Pal(w)$
for the number of distinct nonempty palindromes in $w$ and
$\Pal([w])$ for the number of distinct nonempty palindromes
occurring in the words in $[w]$.
Droubay, Justin and Pirillo proved that $\Pal(w)\le n$~\cite{Droubay}.
For circular words, Simpson proved that $\Pal([w])<5n/3$ and gave
examples with $5n/3-2$ distinct palindromes when $n\ge9$ is divisible
by $3$. He also asked whether his examples for the three residue
classes modulo $3$ are optimal~\cite{SimpsonCircular}.
Using reflective Rauzy graphs of $w^2$, we prove that, for every
$n\ge11$,
\[
 \max_{|w|=n}\Pal([w])=\left\lfloor\frac{5n}{3}\right\rfloor-2.
\]
A binary word attains this maximum for every such $n$.

In Section~\ref{sec:preliminaries}, we recall the notation on words.
In Section~\ref{sec:graphs}, we recall Rauzy graphs and reflective
Rauzy graphs, and give a criterion for a circuit to be independent
of the quasi-small circuits. Sections~\ref{sec:squares},
\ref{sec:axa} and~\ref{sec:circular-palindromes} contain the proofs
of the three results.

\section{Preliminaries}\label{sec:preliminaries}

We use the terminology and notation of~\cite{BL25,LothaireApplied}.
All logarithms are natural unless a base is indicated.
Let $A$ be a finite alphabet. A {\em word} is a finite sequence
$w=w_1w_2\cdots w_n$ of letters in $A$. Its {\em length} is $|w|=n$.
The {\em empty word} is denoted by $\varepsilon$, and
$\Alphabet(w)=\{w_i:1\le i\le n\}$.
For $1\le i\le j\le n$, put $w[i,j]=w_i\cdots w_j$.
These words are the nonempty {\em factors} of $w$; a factor is
{\em proper} if it is different from $w$.
We write $w_p(i)=w[1,i]$ for the prefix of length $i$ and
$w_s(i)=w[i,n]$ for the suffix beginning at position $i$.
We put $w_p(0)=w_s(n+1)=\varepsilon$ and, when an empty interval
occurs, $w[i,i-1]=\varepsilon$.
Let $\Fac_m(w)$ be the set of distinct factors of length $m$ and
$\Fac(w)$ the set of all factors. Thus $\Fac_0(w)=\{\varepsilon\}$,
and $\Fac_m(w)=\varnothing$ for $m>n$.
The pattern-counting functions below count distinct nonempty factors.

Two nonempty words $u,v$ are {\em conjugate} if $u=xy$ and $v=yx$
for some words $x,y$. The {\em conjugacy class} of $u$ is denoted
by $[u]$. For a nonempty word $u$ and an integer $k\ge1$, the
{\em $k$-power} $u^k$ is the concatenation of $k$ copies of $u$.
In particular, a {\em square} is a $2$-power.
For a rational number $\alpha\ge1$ such that $\alpha|u|$ is an
integer, the {\em rational power} $u^\alpha$ is the prefix of
$u^\omega=uuu\cdots$ of length $\alpha|u|$. Equivalently,
$u^\alpha=u^{\lfloor\alpha\rfloor}u'$, where $u'$ is the prefix
of $u$ of length $(\alpha-\lfloor\alpha\rfloor)|u|$.

A nonempty word is {\em primitive} if it is not an integer power
of exponent at least $2$ of a shorter word. Every nonempty word $w$
has a unique representation $w=p^j$ with $p$ primitive and $j\ge1$
an integer. We call $p$ the {\em primitive root} of $w$ and write
$\rootword(w)=p$. The set of primitive factors of $w$ is denoted
by $\Prim(w)$. For $m\ge0$, put
$[u]_m=\Fac_m(u^\omega)$; in particular, $[u]_0=\{\varepsilon\}$.

A {\em border} of a word is a nonempty proper prefix that is also
a suffix. A word is {\em bordered} if it has a border and
{\em unbordered} otherwise.
Fix a total order on $A$ and extend it lexicographically to words,
with a proper prefix smaller than the word containing it.
A primitive word is {\em Lyndon} if it is the least word in its
conjugacy class. A Lyndon word is unbordered and is smaller than
each of its nonempty proper suffixes~\cite{Lothaire}.
A word $x=x_1\cdots x_L$ has period $q>0$ if
$x_t=x_{t+q}$ for $1\le t\le L-q$.

Let $\Sq(w)$ be the number of distinct nonempty square factors in
$w$, and put
\[
 \Power(w)=\{q\in\Fac(w):q=p^k,\ p\ne\varepsilon,\ k\in\N,\ k\ge2\}.
\]
For a primitive word $p$, define
\[
\begin{aligned}
 \Class_p(w)&=\{q^k\in\Fac(w):q\in[p],\ k\ge2\},\\
 E_p(w)&=\{q^{2k}\in\Fac(w):q\in[p],\ k\ge1\},\\
 O_p(w)&=\{q^{2k+1}\in\Fac(w):q\in[p],\ k\ge1\},
\end{aligned}
\]
where the exponents are integers. Put
\[
 \Class(w)=\{[p]:p\in\Prim(w),\ p^2\in\Fac(w)\}.
\]
The sets $\Class_p(w),E_p(w),O_p(w)$ depend only on $[p]$.
The uniqueness of the primitive root gives
\[
 \Sq(w)=\sum_{[p]\in\Class(w)}|E_p(w)|.
\]
For convenience, put
\[
 O(w)=\sum_{[p]\in\Class(w)}|O_p(w)|.
\]
For any nonempty word $u=p^i$ with $p$ primitive, we also write
$O_u(w)=O_p(w)$.

An $AXA$-factor is a word $axa$, where $a\ne\varepsilon$ and
$x\in A$ is a single letter. We set
\[
 \AXA(w)=\#\{axa\in\Fac(w):a\ne\varepsilon,\ x\in A\}.
\]

For a word $x=x_1\cdots x_k$, its reversal is
$x^R=x_k\cdots x_1$, with $\varepsilon^R=\varepsilon$.
A word $x$ is a palindrome if $x=x^R$. Let
\[
 \pal(w)=\{x\in\Fac(w):|x|\ge1,\ x=x^R\},\qquad
 \pal([w])=\bigcup_{v\in[w]}\pal(v).
\]
We write $\Pal(w)=|\pal(w)|$ and $\Pal([w])=|\pal([w])|$.

\begin{proposition}[Fine--Wilf {\cite{FW65}}]\label{prop:FW}
\label{lem:fine-wilf}
If a finite word of length $L$ has periods $a,b$ and
$L\ge a+b-\gcd(a,b)$, then it has period $\gcd(a,b)$.
\end{proposition}

\section{Graphs, Rauzy graphs and reflective Rauzy graphs}\label{sec:graphs}

\subsection{Terminology on graphs}

We recall the graph terminology. A finite directed graph $G=(V,E)$
consists of a set $V$ of vertices and a set $E$ of edges, each with an
ordered pair of endpoints. Loops and parallel edges are allowed.
If an edge has endpoints $(v_1,v_2)$, we say that it is from $v_1$ to
$v_2$ and that it connects these two vertices.
A chain is a finite sequence
$A_0,B_1,A_1,B_2,\ldots,B_k,A_k$ in which each $A_i$ is a vertex
and each $B_i$ is an edge connecting $A_{i-1}$ and $A_i$.
A path is a chain in which each $B_i$ is directed from $A_{i-1}$
to $A_i$. A graph is called {\em weakly connected} if any two vertices
are connected by a chain.

A nonempty closed path is a circuit, and a nonempty closed chain is a
cycle. The length of a path or chain is its number of edge traversals.
A path or chain is elementary if its vertices are pairwise distinct
apart from a possible equality of its initial and terminal vertices.
Write $M\sqsubset G$ when $M$ is a subgraph of $G$.

With respect to the given orientations of the edges of $G$, the
vector-cycle $\mu(C)$ of a cycle $C$ has one coordinate for each edge;
that coordinate is the number of traversals in the given direction
minus the number in the opposite direction.
A family of cycles is {\em independent} if its vector-cycles are
linearly independent over $\Q$.
Let $\Indep(G)$ be the maximum size of such a family.
For a weakly connected graph, its cyclomatic number is
\[
 \chi(G)=|E|-|V|+1.
\]

\begin{lemma}[{\cite[Chapter~4, Theorem~2]{Berge}}]
For any weakly connected directed graph $G$, one has
$\Indep(G)=\chi(G)$.
In particular, every independent family of directed circuits has
at most $\chi(G)$ members.
\end{lemma}

\subsection{Rauzy graphs}

Let $w$ be a finite word of length $n\ge1$. For $0\le i\le n$, the
Rauzy graph $\Gamma_i(w)$ has vertex set $\Fac_i(w)$ and edge set
$\Fac_{i+1}(w)$. An edge starts at its length-$i$ prefix and ends
at its length-$i$ suffix. In particular, $\Gamma_0(w)$ has the single
vertex $\varepsilon$ and one loop for each letter occurring in $w$.

The successive factors of $w$ form a path containing all the edges
and vertices of $\Gamma_i(w)$, so this graph is weakly connected;
see also~\cite[Proposition~32, Remark~33]{Reflection}.
Let
\[
 \Gamma(w)=\bigsqcup_{i=0}^{n}\Gamma_i(w).
\]

Let $q$ be primitive. Whenever $[q]_{i+1}\subseteq\Fac_{i+1}(w)$,
write
\[
 C(q,i)=([q]_i,[q]_{i+1})
\]
for the corresponding subgraph of $\Gamma_i(w)$.

\begin{samepage}
Reading one period of $q^\omega$ gives a closed path of length $|q|$
with support $C(q,i)$. Its vector-cycle is denoted by
\[
 \mu(q,i)=\sum_{j=1}^{|q|}\mathbf e_{q^\omega[j,j+i]},
\]
\end{samepage}
where $\mathbf e_x$ is the unit vector corresponding to the edge $x$.
If $i<|q|-1$, this path may repeat vertices and edges, and these
repetitions are counted in $\mu(q,i)$.
If $i\ge |q|-1$, the path is elementary and we also denote it by
$C(q,i)$~\cite[Lemmas~11--12]{LiLie}.
Indeed, two conjugates of $q$ with the same length-$(|q|-1)$ prefix
must also have the same final letter, since they have the same number
of occurrences of each letter. They are therefore equal. As $q$ is
primitive, its $|q|$ conjugates are distinct, so the $|q|$ vertices
visited during one period are distinct whenever $i\ge |q|-1$.

An elementary circuit in $\Gamma_i(w)$ is small if its length is at
most $i$. Every such circuit has the form $C(q,i)$ for a primitive
$q$ with $|q|\le i$~\cite[Lemma~10]{BL25}.
It is primitive if its length is $i+1$.
A circuit is quasi-small if it is small or primitive~\cite{LiLie}.
Thus the quasi-small circuits in $\Gamma_{m-1}(w)$ are precisely the
$C(q,m-1)$ with $q$ primitive, $|q|\le m$, and
$[q]_m\subseteq\Fac_m(w)$.

\begin{lemma}[{\cite[proof of Theorem~2]{LiLie}}]\label{lem:quasi-small-independent}
The quasi-small circuits in each Rauzy graph are independent.
\end{lemma}

For $\Gamma_0(w)$ this is immediate, since its quasi-small circuits
are its individual loops.

\subsection{Reflective equivalence and reflective Rauzy graphs}\label{sec:reflective}

We use the notation of~\cite{LiSongSubmitted}. Two words
$x,y$ are reflectively equivalent if $x=y$ or $x^R=y$. The reflection
class of $x$ is $[x]_{\sim_R}=\{x,x^R\}$. For $1\le k\le n$, let
\[
 \Fac^R_k(w)=\{[x]_{\sim_R}:[x]_{\sim_R}\cap\Fac_k(w)\ne\varnothing\},
 \qquad \Fac^R(w)=\bigcup_{1\le k\le n}\Fac^R_k(w).
\]
For $[x]_{\sim_R}\in\Fac^R(w)$, put
\[
 \rho([x]_{\sim_R})=\max\bigl([x]_{\sim_R}\cap\Fac(w)\bigr),
 \qquad \sigma([x]_{\sim_R})=\max\{x,x^R\},
\]
where the maximum is taken in the lexicographic order.

For $1\le s\le n-1$, the reflective Rauzy graph $K_s(w)$ has vertex
set $\Fac^R_s(w)$ and edge set $\Fac^R_{s+1}(w)$. An edge $e$ is
directed from the class of the length-$s$ prefix of $\rho(e)$ to the
class of its length-$s$ suffix~\cite{Reflection,LiSongSubmitted}. Let
\[
 K(w)=\bigsqcup_{s=1}^{n-1}K_s(w),\qquad
 \pi_s:\Gamma_s(w)\longrightarrow K_s(w),
\]
where $\pi_s$ sends each factor to its reflection class.
This map sends paths to chains: a traversal of an edge $x$ is sent
to a forward traversal of $[x]_{\sim_R}$ if
$x=\rho([x]_{\sim_R})$, and to a backward traversal otherwise.
Consequently, each $K_s(w)$ is weakly connected; see
also~\cite[Proposition~38]{Reflection}.

\begin{lemma}[{\cite{LiSongSubmitted}}]
Let $\Pal_+(w)=\{x\in\pal(w):|x|>1\}$. There is a bijection from
$\Pal_+(w)$ to the set of circuits of length $1$ in $K(w)$, given by
\[
 x\longmapsto
 \bigl(\{[x^-]_{\sim_R}\},\{[x]_{\sim_R}\}\bigr)
 \quad\text{in }K_{|x|-1}(w),\qquad x^-=x_1\cdots x_{|x|-1}.
\]
\end{lemma}

\begin{proof}
An edge $[x]_{\sim_R}$ is a loop exactly when the length-$(|x|-1)$
prefix and suffix of $x$ are reflectively equivalent.
If they are equal, all letters of $x$ are equal; if one is the
reversal of the other, $x=x^R$. Thus a loop corresponds exactly to a
palindrome $x$ of length at least $2$, whose reflection class is the
singleton $\{x\}$.
\end{proof}

Small circuits have distinct lexicographically greatest
edges~\cite[Lemma~14]{BL25}. We will use the following form for
quasi-small circuits.

\begin{lemma}\label{lem:distinct}
The lexicographically least edges of distinct quasi-small circuits
in a fixed Rauzy graph are pairwise distinct.
Moreover, if $e$ is the lexicographically least edge of $C(r_1,m)$
and is also an edge of a distinct quasi-small circuit $C(r_2,m)$,
then $|r_2|>|r_1|$.
\end{lemma}

\begin{proof}
Choose the Lyndon representative $r$ of each root class.
The least edge of $C(r,m)$ is
$e_r=r^\omega[1,m+1]$, since $|r|\le m+1$ and the first $|r|$
letters distinguish the conjugates of $r$.
This edge has least period $|r|$: it has period $|r|$ and begins with
the unbordered word $r$.
If $e_r\in[s]_{m+1}$, then $|s|$ is a period of $e_r$, so
$|s|\ge |r|$. Equality implies that $r$ and $s$ are conjugate and
hence define the same circuit. This proves the second statement.
If two distinct quasi-small circuits had the same least edge,
applying this statement in both directions would give a contradiction.
\end{proof}

\subsection{A criterion for independence from quasi-small circuits}

We now give a criterion for a circuit to be independent of all
quasi-small circuits.

\begin{lemma}\label{lem:two-Lydon}
For Lyndon words $r,s$,
\begin{equation}\label{eq:cyclic-lyndon-factor}
 |r|<|s|,\quad r\in\Fac(s^\omega)\quad\Longrightarrow\quad r\in\Fac(s).
\end{equation}
\end{lemma}

\begin{proof}
Suppose that $r\notin\Fac(s)$. An occurrence of $r$ in $s^\omega$
must cross a boundary between two copies of $s$. Since $|r|<|s|$,
we can write $r=ab$, where $a$ is a nonempty proper suffix of $s$
and $b$ is a nonempty proper prefix of $s$.
The Lyndon property gives $s<a$ and $r<b$, while the proper-prefix
relations give $a<r$ and $b<s$. Thus
$s<a<r<b<s$, a contradiction.
\end{proof}

\begin{proposition}\label{prop:edge-criterion}
Let $1\le m\le |w|$, let $C$ be a circuit in $\Gamma_{m-1}(w)$,
and let $E(C)$ be its edge set. Suppose that there exists
$e\in E(C)$ such that
\[
 e\notin[r]_m
\]
for every Lyndon word $r$ that is a factor of an edge of $C$ and
satisfies $[r]_m\subseteq\Fac_m(w)$.
Then $\mu(C)$ does not belong to the span of the vector-cycles of
the quasi-small circuits in $\Gamma_{m-1}(w)$.
\end{proposition}

\begin{proof}
Suppose to the contrary that
\[
 \mu(C)=\sum_{r\in\mathcal R}\lambda_r\mu(r,m-1),
\]
where $\mathcal R$ is a set of distinct Lyndon words with $|r|\le m$
and $[r]_m\subseteq\Fac_m(w)$, and each $\lambda_r$ is a nonzero
rational number.
Since the $e$-coordinate of $\mu(C)$ is positive, there is some
$r_1\in\mathcal R$ such that $e\in[r_1]_m$.
For $r\in\mathcal R$, write $e_r=r^\omega[1,m]$ for the least edge
of $C(r,m-1)$.

If $e_{r_1}\notin E(C)$, its coordinate on the left is zero, so
another circuit in the sum must contain $e_{r_1}$. Choose its root
$r_2\in\mathcal R$. Lemma~\ref{lem:distinct} gives
$|r_2|>|r_1|$.
Repeating this argument produces roots $r_1,\ldots,r_k\in\mathcal R$
such that
\[
\begin{gathered}
 |r_1|<|r_2|<\cdots<|r_k|\le m,\\
 e_{r_i}\in[r_{i+1}]_m\quad(1\le i<k),
 \qquad e_{r_k}\in E(C).
\end{gathered}
\]
The process must terminate because the root lengths strictly increase.
For each $i<k$, the word $r_i$ is a prefix of $e_{r_i}$ and hence a
factor of $r_{i+1}^\omega$. Lemma~\ref{lem:two-Lydon} therefore
implies that $r_i$ is a factor of $r_{i+1}$.
Consequently, $r_1$ is a factor of $r_k$, and thus of the edge
$e_{r_k}$ of $C$.
But $[r_1]_m\subseteq\Fac_m(w)$ and $e\in[r_1]_m$, contrary to
the choice of $e$.
\end{proof}

\section{Squares in finite words}\label{sec:squares}

In this section, we will prove the following theorem.

\begin{theorem}\label{thm:main}
Let $w$ be a finite word of length $n\ge1$. Then
\[
 \Sq(w)\le n-\frac12\sqrt n+5.
\]
\end{theorem}

To do so, let us introduce some notation. For $1\le m\le n$, let $q_m(w)$ be the number of quasi-small
circuits in $\Gamma_{m-1}(w)$ and put
\[
\begin{aligned}
\chi_{m-1}(w)&=\chi(\Gamma_{m-1}(w))=|\Fac_m(w)|-|\Fac_{m-1}(w)|+1,\\
 \kappa_m(w)&=\chi(\Gamma_{m-1}(w))-q_m(w),\qquad
 \kappa(w)=\sum_{m=1}^{n}\kappa_m(w).
\end{aligned}
\]
By Lemma~\ref{lem:quasi-small-independent}, $\kappa_m(w)\ge0$.
Telescoping gives
\begin{equation}\label{eq:total-circuit-count}
 \sum_{m=1}^{n}\chi_{m-1}(w)=n,\qquad
 \sum_{m=1}^{n}q_m(w)=n-\kappa(w).
\end{equation}

\begin{lemma}\label{lem:budget}\label{prop:host}
For every finite word $w$ of length $n\ge1$,
\[
 O(w)+\kappa(w)+|\Class(w)|\le n-\Sq(w).
\]
\end{lemma}
\begin{proof}
For each $[p]\in\Class(w)$, choose $p$ so that $p^2\in\Fac(w)$.
This square contains every conjugate of $p$.
Thus $C(p,|p|-1)$ is a primitive circuit, as in~\cite{LiLie}.
Different classes give different primitive circuits.
By \cite[Lemma~10]{LiPachockiRadoszewski}, there is an injection from
$\Power(w)$ to the small circuits in the Rauzy graphs.
These two families of circuits are disjoint. Since
$|\Power(w)|=\Sq(w)+O(w)$, Equation~\eqref{eq:total-circuit-count} gives
\[
 \Sq(w)+O(w)+|\Class(w)|\le\sum_{m=1}^{n}q_m(w)=n-\kappa(w).
\]
This proves the statement.
\end{proof}

The following estimates will be useful; see also~\cite{LiSongSubmitted}.

\begin{corollary}\label{lem:periodic-odd-powers}\label{prop:odd}
Let $y\in\Fac(v)$ have length $L$ and period $q$, where $1\le q\le L$.
Then
\[
 L\le3q+2|O_{y[1,q]}(v)|.
\]
Moreover, if $L=3q+s$ with $s\ge0$, then
\[
 |O_{y[1,q]}(v)|\ge\min\{q,s+1\}.
\]
\end{corollary}
\begin{proof}
Let $p$ be the primitive root of $y[1,q]$, put $d=|p|$, and write
$M=|O_p(v)|$. Since $d\mid q$, the word $y$ also has period $d$.
For each integer $j\ge1$, its factors of length $(2j+1)d$ give
\[
 \min\{d,\max\{0,L-(2j+1)d+1\}\}
\]
distinct odd powers in this class. The powers obtained for different
values of $j$ have different lengths.

If $L<3d$, the first statement is immediate. Otherwise, write
$L=3d+2td+h$, where $t\ge0$ and $0\le h<2d$. The preceding count gives
\[
 M\ge td+\min\{d,h+1\}\ge\frac{L-3d}{2}.
\]
Thus $L\le3d+2M\le3q+2M$.

Now let us suppose that $L=3q+s$. If $d=q$, the cubes alone give
$M\ge\min\{q,s+1\}$. Otherwise, write $q=ed$ with $e\ge2$.
The word $y$ contains all $d$ conjugates of each odd power of $p$
with exponent $3,5,\ldots,2e+1$, since
\[
 (2e+1)d+(d-1)\le3ed\le L.
\]
These are $ed=q$ distinct odd powers, and the statement follows.
\end{proof}

We will also use the following consequence of the second statement:
if $M=|O_{y[1,q]}(v)|<q$, then $L\le3q+M$.
Indeed, if $L>3q+M$, that statement would give
$M\ge\min\{q,L-3q+1\}>M$.

The proof of Theorem~\ref{thm:main} is based on the following two
propositions. For a nonempty word $v$, let $H_v$ and $K_v$ be the least
positive integers such that $v_p(H_v)$ and $v_s(|v|-K_v+1)$,
respectively, occur only once in $v$.

\begin{proposition}\label{prop:root-defect}
Let $w$ contain a square $u^2$, where $u$ is primitive and $|u|\ge2$.
Let $v$ be the Lyndon conjugate of $u$. Then
\[
 \kappa(w)\ge |v|-H_v-K_v.
\]
\end{proposition}

\begin{proposition}\label{prop:unbordered-length}
Let $v$ be an unbordered word of length at least $2$.  Then
\[
  |v|\leq 16\bigl(|v|-H_v-K_v+2\bigr)+16O(v).
\]
\end{proposition}

We first prove Proposition~\ref{prop:root-defect}.

\begin{lemma}\label{lem:unique-ends}
Let $v$ be a Lyndon word. Let $P$ be a nonempty prefix and $S$ a
nonempty suffix of $v$, each occurring exactly once in $v$.
For every proper Lyndon factor $R$ of $v$, one has
\[
 SP\notin\Fac(R^\omega).
\]
\end{lemma}

\begin{proof}
Put $p=|P|$, $s=|S|$ and $r=|R|$. Suppose to the contrary that
$SP$ occurs in $R^\omega$, and let $t=\min\{p,r\}$.
Since $v$ and $R$ are Lyndon words, comparison with their conjugates
beginning at an occurrence of $R$ in $v$ and at the displayed
occurrence of $P$ in $R^\omega$, respectively, gives
\[
 v_p(t)\le R_p(t)\le v_p(t).
\]
Thus these words are equal. If $r\le p$, then $R=v_p(r)$.
If $r>p$, then $R$ begins with $P$, and the unique occurrence of
$P$ in $v$ forces $R$ to be a prefix of $v$ as well.

We now prove that the displayed occurrence of $P$ begins at the
beginning of a copy of $R$. If $p\ge r$, its first $r$ letters
are $R$, and the statement follows from the primitivity of $R$.
Suppose that $p<r$ and that $P$ begins $a$ letters after the beginning
of a copy of $R$, where $1\le a<r$. If $a+p\le r$, this gives
a second occurrence of $P$ inside the prefix $R$ of $v$.
If $a+p>r$, put $d=r-a$. The suffix of $R$ of length $d$
equals $P[1,d]=R[1,d]$, giving a nonempty proper border of $R$.
Both cases are impossible.

Consequently the displayed occurrence of $S$ ends at the end of a
copy of $R$. If $s\le r$, then $S$ is a suffix of the proper prefix
$R$ of $v$, giving a second occurrence of $S$ in $v$.
If $s>r$, then $R$ is both a proper prefix and a suffix of $v$,
contrary to the fact that a Lyndon word is unbordered.
\end{proof}

\begin{proof}[of Proposition~\ref{prop:root-defect}]
We may assume that $H_v+K_v<|v|$.
For $H_v+K_v\le m<|v|$, the square $u^2$ contains every word in
$[v]_m$. Let $C$ be the closed path following one period of
$v^\omega$ in $\Gamma_{m-1}(w)$; its edge set is $[v]_m$.
By \eqref{eq:cyclic-lyndon-factor}, every Lyndon factor of an edge
of $C$ is a proper factor of $v$.
Put $P=v_p(H_v)$ and $S=v_s(|v|-K_v+1)$.
The edge
\[
 e=S\,v_p(m-K_v)\in[v]_m
\]
contains $SP$. By Lemma~\ref{lem:unique-ends}, $e\notin[r]_m$
for any proper Lyndon factor $r$ of $v$.
Proposition~\ref{prop:edge-criterion} therefore shows that $\mu(C)$
is not in the span of the quasi-small circuits.
Together with Lemma~\ref{lem:quasi-small-independent}, this gives
$\kappa_m(w)\ge1$ for all $H_v+K_v\le m<|v|$.
Summing proves the result.
\end{proof}

\begin{proof}[of Proposition~\ref{prop:unbordered-length}]
Put $n=|v|$, $a=H_v-1$, $b=K_v-1$, $g=n-a-b$,
and $O=O(v)$. If $a>0$, let $i$ be the least positive integer
such that $v[1,a]=v[i+1,i+a]$; if $a=0$, put $i=1$.
Similarly, if $b>0$, let $j$ be the least positive integer such that
$v[n-b+1,n]=v[n-b-j+1,n-j]$; if $b=0$, put $j=1$.
Reversing $v$ and interchanging $a,b$ and $i,j$ if necessary,
which does not change $O(v)$, assume that $i\ge j$, and put
\[
 c=n-b+1,\qquad P=v[1,a+i],\qquad Q=v[c-j,n].
\]
The factors $P$ and $Q$ have periods $i$ and $j$, respectively.
Since $c=a+g+1$, their occurrence intervals overlap exactly when
$i+j>g$, in which case the overlap has length $i+j-g$.

Put $d=\gcd(i,j)$. We first prove $g>d\ge1$.
Suppose to the contrary that $g\le d$. Then $P$ and $Q$ overlap in
\[
 (a+i)-(c-j)+1=i+j-g\ge i+j-d\ge\max\{i,j\}
\]
positions. Proposition~\ref{prop:FW} gives period $d$ on this overlap.
Since $d\mid i,j$ and the overlap contains a full period of both
factors, this period extends to $P\cup Q=v$.
This contradicts unborderedness, since $d<n$.

Suppose that $n>16h$, where $h=g+O$.
Corollary~\ref{lem:periodic-odd-powers} gives
\[
 a\le2i+2O,\qquad b\le2j+2O,\qquad i\le2j+g+2O.
\]
If $i\ge g$, then $P$ and $Q$ overlap in $i+j-g\ge j$ positions.
Applying Corollary~\ref{lem:periodic-odd-powers} to this overlap,
which has period $j$, gives $i+j-g\le3j+2O$.
If $i<g$, the last inequality in the display is immediate.
Hence $n\le3g+6j+8O$.
It follows that $j>h$, since otherwise
$n\le9g+14O\le14h$.
As $i,j>O$, the consequence of Corollary~\ref{lem:periodic-odd-powers}
stated above gives
\begin{equation}
 a\le2i+O,\qquad b\le2j+O,\qquad
 n\le2(i+j)+g+2O.
 \label{eq:lemma9-direct-endpoints}
\end{equation}
Also $i>j$ and $i\ne2j$, since $\gcd(i,j)<g<j$.

Put $p=i-j$.
If $i\ge c$, then $v_t=v_{t+i}=v_{t+p}$ for $1\le t\le a$,
contradicting the minimality of $i$.
Thus $i<c$, and the same comparisons for $c-i\le t\le a$
show that $X=v[c-i,a+p]$ has period $p$.
Set $r=\min\{p,j\}$ and $s=|p-j|$, so that
$i=2r+s$ and $j\le r+s$. Choose
\[
\begin{array}{c|cc}
 & p<j & p>j\\ \hline
 A & X & v[c-j,a+i]\\
 B & v[c-s,a+j] & v[c-p,a+s].
\end{array}
\]
The factor $A$ has period $r$.
The periods of $X,Q$ give
\[
\begin{array}{ll}
 v_t=v_{t-p}=v_{t+s}
   & (p<j,\ c-s\le t\le a+p),\\
 v_t=v_{t+p}=v_{t+s}
   & (p>j,\ c-p\le t\le a),
\end{array}
\]
so $B$ has period $s$.
Their lengths are
\[
 |A|=3r+s-g,\qquad |B|=r+2s-g.
\]
Set $\alpha=|O_{A[1,r]}(v)|$ and
$\beta=|O_{B[1,s]}(v)|$.
Corollary~\ref{lem:periodic-odd-powers} and
\eqref{eq:lemma9-direct-endpoints} give
\[
 s\le g+2\alpha\le g+2O,\qquad
 n\le6r+4s+g+2O.
\]
If $r\le h$, then $n\le11g+16O\le16h$, a contradiction.
Hence $r>h$. Applying the refined estimate to $A$ and the
first estimate to $B$, we obtain
\[
 s\le g+\alpha\le h<r,\qquad r\le s+g+2\beta.
\]
If the primitive roots of $A[1,r]$ and $B[1,s]$ were conjugate,
their common length $e$ would divide $r,s$, giving $3e\le r+s$.
Since $A$ would have period $e$,
Corollary~\ref{lem:periodic-odd-powers} would imply
\[
 3r+s-g\le3e+2O\le r+s+2O,
\]
contrary to $r>g+O$.
Thus $\alpha+\beta\le O$, and consequently
\[
 r+s\le3g+2(\alpha+\beta)\le3g+2O.
\]

Finally, $j,p\ge r>h$ and \eqref{eq:lemma9-direct-endpoints}
imply $|P|\ge n-j$ and $|Q|\ge n-2i$.
If $n>2i+j$, then, for $1\le t\le n-2i-j$, their periods give
\[
 v_t=v_{t+i}=v_{t+2i}=v_{t+2i+j}.
\]
This would give a proper period of $v$, contrary to unborderedness.
Thus $n\le2i+j$, and
\[
 n\le2i+j\le5(r+s)\le15g+10O<16h,
\]
the required contradiction.
\end{proof}

\begin{proof}[of Theorem~\ref{thm:main}]
Write $D=n-\Sq(w)$, $O=O(w)$, and $\kappa=\kappa(w)$.
Let $[u_1],\ldots,[u_t]$ be all the elements of $\Class(w)$,
with representatives chosen so that $u_i^2\in\Fac(w)$.

For a fixed $i$, there are at most $|u_i|$ squares $q^2$ with $q\in[u_i]$.
Every remaining square has the form $q^{2j}$ with $q$ primitive and
$j\ge2$. The map $q^{2j}\mapsto q^{2j-1}$ injects these squares into
the odd powers counted by $O$.
Consequently,
\begin{equation}\label{eq:square-classes}
 \Sq(w)\le O+\sum_{i=1}^{t}|u_i|.
\end{equation}

For $|u_i|\ge2$, let $v$ be the Lyndon conjugate of $u_i$.
Since $u_i^2\in\Fac(w)$, one has $v\in\Fac(w)$ and $O(v)\le O$.
By Propositions~\ref{prop:root-defect} and~\ref{prop:unbordered-length},
\[
\begin{aligned}
 |u_i|=|v|
 &\le16\bigl(|v|-H_v-K_v+2\bigr)+16O(v)\\
 &\le16(\kappa+O+2).
\end{aligned}
\]
The same bound is immediate when $|u_i|=1$.

Put $T=O+\kappa$.
Lemma~\ref{lem:budget} gives $T+t\le D$; in particular, $0\le t\le D$.
Using \eqref{eq:square-classes}, we obtain
\[
\begin{aligned}
 \Sq(w)
 &\le T+16t(T+2)\\
 &\le16t(D-t)+D+31t\\
 &\le4D^2+32D.
\end{aligned}
\]
Therefore
\[
 |w|=\Sq(w)+D\le4D^2+33D\le4(D+5)^2.
\]
Since $D\ge0$, taking square roots gives
$\Sq(w)\le |w|-\frac12\sqrt{|w|}+5$.
\end{proof}

\section{\texorpdfstring{$AXA$}{AXA}-factors in finite words}\label{sec:axa}

In this section, we prove the following theorem. 

\begin{theorem}\label{thm:axa-deficit-bound}
Let $w$ be a finite word of length $n\ge16$. Then
\[
 \AXA(w)\le n-\frac{\log n}{17\log\log n}.
\]
The constant is independent of the size of the alphabet.
\end{theorem}

To do so, we first construct an injection into the quasi-small circuits.

\begin{lemma}\label{lem:axa-budget}
Let $w$ be a nonempty finite word. There is an injection from the
disjoint union of its AXA-factors, its letters, and the odd powers
counted by $O(w)$ to the quasi-small circuits in $\Gamma(w)$.
Consequently,
\[
 \AXA(w)+|\Alphabet(w)|+O(w)+\kappa(w)\le |w|.
\]
\end{lemma}

\begin{proof}
We follow the construction in~\cite[Lemmas~8 and~10]{LiPachockiRadoszewski}.
For an AXA-factor $axa$, write $ax=q^k$ with $q$ primitive, and
associate the pair $(q,2k)$. Associate $(x,2)$ with each letter $x$,
and $(q,2k+1)$ with each odd power $q^{2k+1}$, where $q$ is primitive.
These associations give a bijection from the stated disjoint union
to the pairs $(q,j)$ with $q$ primitive, $j\ge2$, and
\[
 \begin{cases}
 q^{j-1/|q|}\in\Fac(w),&j\text{ even},\\
 q^j\in\Fac(w),&j\text{ odd}.
 \end{cases}
\]

Fix a conjugacy class $[p]$ contributing such pairs, and put $d=|p|$.
Let $h$ be the largest second coordinate in this class, and let
$a$ be the number of pairs $(q,h)$. Then $1\le a\le d$.
Each corresponding factor has length at least $hd-1$, and contains
all $d$ factors required at each level $2\le j<h$.
Hence the number of pairs in this class is
\[
 t=(h-2)d+a.
\]

Put $M=d+t-1=(h-1)d+a-1$. For any $u\in[p]_M$, at least
$d-a+1$ of the $d$ possible level-$h$ factors contain $u$:
place $u$ at each of the first $d-a+1$ positions, using the fact
that their length is at least $hd-1=M+d-a$. These choices give
distinct starting phases. Thus at most $a-1$ of these factors fail to contain $u$.
Since $a$ occur in $w$, it follows that $[p]_M\subseteq\Fac_M(w)$.
Consequently, $\Gamma(w)$ contains the $t$ quasi-small circuits
\[
 C(p,d-1),\ C(p,d),\ \ldots,\ C(p,d+t-2).
\]
Order the pairs in this class as $z_1,\ldots,z_t$, and put
\[
 f(z_r)=C(p,d+r-2)\qquad(1\le r\le t).
\]
Different primitive conjugacy classes give different circuits,
so these maps together give the required injection.
Finally, \eqref{eq:total-circuit-count} gives the inequality.
\end{proof}

We next consider the primitive roots of AXA-factors.

\begin{lemma}\label{lem:axa-primitive-root}
Let $u$ be a primitive word of length $d\ge2$ such that
$[u]_d\subseteq\Fac_d(w)$, and let $v$ be its Lyndon conjugate. Then
\[
 \kappa(w)\ge d-H_v-K_v,
 \qquad
 d\le16\bigl(\kappa(w)+O(w)+2\bigr).
\]
In particular, these inequalities hold if $u^{2-1/d}\in\Fac(w)$.
\end{lemma}

\begin{proof}
We first prove the first inequality, using the argument of
Proposition~\ref{prop:root-defect}. If $H_v+K_v\ge d$, it follows from
$\kappa(w)\ge0$. Otherwise, fix $H_v+K_v\le m<d$. The hypothesis gives
$[v]_m\subseteq\Fac_m(w)$. Thus following one period of $v^\omega$ gives
a closed path $C$ in $\Gamma_{m-1}(w)$ with edge set $[v]_m$.
By \eqref{eq:cyclic-lyndon-factor}, every Lyndon factor of an edge of
$C$ is a proper factor of $v$.

Put $P=v_p(H_v)$ and $S=v_s(d-K_v+1)$. The edge
\[
 e=S\,v_p(m-K_v)\in[v]_m
\]
contains $SP$. By Lemma~\ref{lem:unique-ends}, $e\notin[r]_m$ for every
proper Lyndon factor $r$ of $v$. Proposition~\ref{prop:edge-criterion}
therefore shows that $\mu(C)$ is not in the space spanned by the
vector-cycles of the quasi-small circuits. Hence $\kappa_m(w)\ge1$. Summing over the
$d-H_v-K_v$ possible values of $m$ proves the first inequality.

The word $v$ is an unbordered factor of $w$, so $O(v)\le O(w)$.
By Proposition~\ref{prop:unbordered-length},
\[
\begin{aligned}
 d&\le16\bigl(d-H_v-K_v+2\bigr)+16O(v)\\
  &\le16\bigl(\kappa(w)+O(w)+2\bigr).
\end{aligned}
\]
Finally, the $d$ length-$d$ factors of $u^{2-1/d}$ are precisely the
conjugates of $u$. This proves the last statement.
\end{proof}

\begin{proof}[of Theorem~\ref{thm:axa-deficit-bound}]
Put
\[
 \Delta=n-\AXA(w),\qquad \sigma=|\Alphabet(w)|.
\]
By Lemma~\ref{lem:axa-budget},
\begin{equation}\label{eq:axa-deficit-budget}
 \sigma+O(w)+\kappa(w)\le\Delta.
\end{equation}
Suppose first that $\sigma\ge2$. Then $2\le\sigma\le\Delta$.

Every AXA-factor has the form $p^{2k-1/d}$, where $p$ is primitive,
$d=|p|$ and $k\ge1$. For $k\ge2$, the map
\[
 p^{2k-1/d}\longmapsto p^{2k-1}
\]
is an injection into the odd powers counted by $O(w)$. Indeed, its
image is a prefix of the original factor and determines $p$ and $k$
uniquely.

It remains to count the factors $p^{2-1/d}$. Here $d\ge2$, since the
repeated word in an AXA-factor is nonempty. By
Lemma~\ref{lem:axa-primitive-root} and \eqref{eq:axa-deficit-budget},
\[
 d\le16\bigl(\kappa(w)+O(w)+2\bigr)
  \le16(\Delta-\sigma+2)\le16\Delta.
\]
For each $d$, there are at most $\sigma^d$ possible words $p$. Hence
\[
 \AXA(w)\le O(w)+\sum_{d=2}^{16\Delta}\sigma^d.
\]
Using $\sigma\le\Delta$ and \eqref{eq:axa-deficit-budget}, we obtain
\[
\begin{aligned}
 n&\le2\Delta-\sigma+\sum_{d=2}^{16\Delta}\sigma^d\\
  &\le2\Delta+\sum_{d=2}^{16\Delta}\Delta^d\\
  &<2\Delta+\Delta^{16\Delta+1}
   \le\Delta^{16\Delta+2},
\end{aligned}
\]
where the last two inequalities use $\Delta\ge2$.

If $\sigma=1$, then
\[
 \AXA(w)=\left\lfloor\frac{n-1}{2}\right\rfloor,\qquad
 \Delta=\left\lceil\frac{n+1}{2}\right\rceil.
\]
Thus $n\le2\Delta-1<\Delta^{16\Delta+2}$ also holds. In both cases,
$\Delta\ge2$, and therefore
\[
 \log n<(16\Delta+2)\log\Delta
 \le17\Delta\log\Delta.
\]
If $\Delta<\log n$, then $\log\Delta<\log\log n$, and
\[
 \Delta>\frac{\log n}{17\log\log n}.
\]
If $\Delta\ge\log n$, the same inequality follows from
$\log\log n>1$, since $n\ge16$. Substituting
$\Delta=n-\AXA(w)$ proves the theorem.
\end{proof}

\section{Palindromes in circular words}\label{sec:circular-palindromes}

In this section, let $w$ be a nonempty word of length $n$. Recall that $\Pal([w])$ is the number of distinct nonempty palindromes occurring in the conjugates of $w$.

\begin{lemma}\label{non-primitive}
  If $w$ is not primitive, then $\Pal([w]) \leq \frac{3n}{2}$.      
\end{lemma}

\begin{proof}
  If $w$ is not primitive, then there is a primitive word $p$ and an integer $i \ge 2$ such that $w=p^i$. Thus, $\pal([w]) \subseteq \pal(wp)$ and
\[
 \Pal([w])\le\Pal(wp)\le |w|+|p|\le\frac{3n}{2},
\]
where $\Pal(wp) \le |w|+|p|$ follows from \cite[Proposition~2]{Droubay}.
\end{proof}

From now on, let us suppose that $w$ is primitive.

\begin{lemma}\label{lem:pal-in-double-pal}
 If $w$ is a concatenation of two palindromes, then $\Pal([w]) \leq \frac{3n}{2}$.    
\end{lemma}

\begin{proof}
We first notice that $\pal([w])\subseteq\pal(w^2)$ and that
$\Pal(w^2)\le2n$ by \cite[Proposition~2]{Droubay}. Let
$\pal^*(w)=\pal(w^2)\setminus\pal([w])$, and let $u,v$ be two
palindromes such that $w=uv$. Put
\[
u'=u[1,\lceil |u|/2\rceil],
\qquad
v'=v[1,\lceil |v|/2\rceil].
\]
Then
$(u')^Rvu'$ and $(v')^Ruv'$ are both palindromic factors of
$w^2$, and both have length at least $n$.

Suppose first that $(u')^Rvu'\ne(v')^Ruv'$. For
$1\le i\le\lceil |u|/2\rceil$ and
$1\le j\le\lceil |v|/2\rceil$, the words
\[
u[i,|u|]vu[1,|u|-i+1],
\qquad
v[j,|v|]uv[1,|v|-j+1]
\]
belong to $\pal^*(w)$, since their lengths are strictly greater
than $n$. Within each family, their lengths are distinct. If a
word in the first family were equal to a word in the second,
then $|u|$ and $|v|$ would have the same parity. Taking their
central factors of length $2|u'|+|v|$ would then give
$(u')^Rvu'=(v')^Ruv'$, a contradiction. Thus all the displayed
words are pairwise distinct, and
\[
|\pal^*(w)|
\ge\lceil |u|/2\rceil+\lceil |v|/2\rceil
\ge\frac n2.
\]
Consequently,
\[
\Pal([w])
=\Pal(w^2)-|\pal^*(w)|
\le2n-|\pal^*(w)|
\le\frac{3n}{2}.
\]

Now suppose that $(u')^Rvu'=(v')^Ruv'$. Equality of their
lengths implies that $|u|$ and $|v|$ have the same parity.
Their displayed occurrences in $w^2$ start at
\[
\lfloor |u|/2\rfloor+1
\qquad\text{and}\qquad
|u|+\lfloor |v|/2\rfloor+1,
\]
respectively. The distance between these positions is
\[
|u|+\lfloor |v|/2\rfloor-\lfloor |u|/2\rfloor
=\frac n2.
\]
Since the common word has length at least $n$, its two
occurrences have equal prefixes of length $n$. These prefixes
are conjugates of $w$ whose starting positions differ by
$n/2$. Hence $w=z^2$ for a word $z$ of length $n/2$, and
$w^2=z^4$. Thus $\pal([w])\subseteq\pal(z^3)$, and we conclude
by using
\[
\Pal([w])\le\Pal(z^3)\le|z^3|=\frac{3n}{2},
\]
where the second inequality follows from
\cite[Proposition~2]{Droubay}.
\end{proof}

\begin{remark}
The bound is sharp for infinitely many values of $n$. For instance, for any
integer $m\ge2$ and distinct letters $a,b$, the word
\[
  w=a^{2m-2}bb
\]
has length $2m$ and is a product of two palindromes, namely $a^{2m-2}$ and
$bb$. Its circular word has $3m$ distinct nonempty palindromic factors,
namely $a^i$ for $1\le i\le2m-2$, $a^ibba^i$ for $1\le i\le m-1$,
and $b$, $bb$, $ba^{2m-2}b$.
\end{remark}

From now on, let us suppose that $n\ge11$ and put
$L=\lfloor 2n/3\rfloor$. For $L-1\le k\le n-1$, all positions
may be read modulo $n$, and $k>n/2$.

\begin{proposition}\label{prop:nb-of-right-extensions}
 For any $L-1\le k\le n-1$,
 $0\le |\fac_{k+1}(w^2)|-|\fac_{k}(w^2)|\le2$. Moreover,
 \begin{itemize}
     \item if $|\fac_{k+1}(w^2)|-|\fac_{k}(w^2)| = 0$, then $\Gamma_{k}(w^2)$ is an elementary circuit;
     \item if $|\fac_{k+1}(w^2)|-|\fac_{k}(w^2)| = 1$, then $\Gamma_{k}(w^2)$ contains two independent circuits;
     \item  if $|\fac_{k+1}(w^2)|-|\fac_{k}(w^2)| = 2$, then $\Gamma_{k}(w^2)$ contains two vertex-disjoint small circuits, each containing a special factor. Their sizes are at most $n-k-1$, and hence at most $k/2$ when $k\ge L$.
 \end{itemize}

\end{proposition}

This proposition can be deduced from the following lemmas. Before proving
them, let us give some definitions. Notice that, for any $L-1\le k\le n-1$,
$\fac_{k}(w^2)=\fac_{k}(w^3)$ and $\Gamma_{k}(w^2)=\Gamma_{k}(w^3)$.
A factor $v$ of length $k$ is called \emph{special} if there are two
occurrences
\[
v=w^3[i,i+|v|-1]=w^3[j,j+|v|-1]
\]
such that $w^3[i+|v|]\ne w^3[j+|v|]$. A special factor $v$ is called
\emph{of type I} if there are two such occurrences with
$i<j\le i+|v|-1$ and $j+|v|-i\ge n$. It is called \emph{of type II} if
every pair of occurrences with $i<j\le i+|v|-1$ and different right
extensions satisfies $j+|v|-i\le n-1$.

\begin{lemma}\label{twotype}
If $v$ is a special factor of $w^3$ such that $L-1\le |v|\le n-1$, then $v$ is either of type I or of type II.   
\end{lemma}

\begin{proof}
It is enough to prove that, for any special factor $v$, there are two
occurrences with different right extensions whose starting positions differ
by less than $|v|$. By periodicity, there are integers $1\le i<j\le n$ such that
\[
 v=w^3[i,i+|v|-1]=w^3[j,j+|v|-1],
 \qquad w^3[i+|v|]\ne w^3[j+|v|].
\]
If $j<i+|v|$, then $j-i<|v|$, as required.
Otherwise, $j\ge i+|v|$. Since $|v|\ge L-1>n/2$, we have
\[
 0<n+i-j\le n-|v|<|v|.
\]
Moreover, periodicity gives
\[
 v=w^3[i+n,i+|v|-1+n]=w^3[j,j+|v|-1],
 \qquad w^3[i+|v|+n]\ne w^3[j+|v|].
\]
Thus these two occurrences have different right extensions and their starting
positions differ by less than $|v|$. The alternatives in the definitions of
type~I and type~II now give the statement.
\end{proof}

\begin{lemma}\label{interlaced-occurrences}
Let $L-1\le k\le n-1$, and let $i_1,i_2,i_3,i_4$ be integers such that
\[
1\le i_1\le n,
\qquad
i_1<i_2<i_3<i_4<i_1+n.
\]
Suppose that
\[
\begin{aligned}
U&=w^3[i_1,i_1+k-1]=w^3[i_3,i_3+k-1],\\
V&=w^3[i_2,i_2+k-1]=w^3[i_4,i_4+k-1].
\end{aligned}
\]
Then
\[
w^3[i_1+k]=w^3[i_3+k]
\quad\text{or}\quad
w^3[i_2+k]=w^3[i_4+k].
\]
\end{lemma}

\begin{proof}
Suppose, to the contrary, that
\[
w^3[i_1+k]\ne w^3[i_3+k],
\qquad
w^3[i_2+k]\ne w^3[i_4+k].
\]
Put
\[
I_1=i_2-i_1,\quad I_2=i_4-i_3,\quad
I_3=i_3-i_2,\quad I_4=i_1+n-i_4.
\]
These four integers are positive and satisfy $I_1+I_2+I_3+I_4=n$.
Since
\[
w^3[i_1+n,i_1+n+k-1]=U,
\]
the factors starting at $i_1,i_2,i_3,i_4,i_1+n$ determine two paths
from $U$ to $V$ of lengths $I_1,I_2$ and two paths from $V$ to $U$ of
lengths $I_3,I_4$ in $\Gamma_{k}(w^2)$. The two paths from $U$ to $V$
have different first edges, and the same holds for the two paths
from $V$ to $U$.

Fix the return path of length $I_3$. By following it and then one or the
other path to $V$, we obtain two closed paths of lengths $I_3+I_1,I_3+I_2$.
The periodic words obtained from these paths agree on the word of length
$k+I_3$ read from $V$ to $U$ and differ at the next letter. By the
Fine--Wilf theorem, $k+I_3<(I_3+I_1)+(I_3+I_2)-\gcd(I_3+I_1,I_3+I_2)$. Indeed, agreement
on a factor of the Fine--Wilf length would give this factor the common
period $\gcd(I_3+I_1,I_3+I_2)$, which determines the continuation in both
periodic words. Thus $I_4\le n-k-2$. Interchanging the paths and then
interchanging $U,V$ gives the same bound for $I_1,I_2,I_3$. Since
$k\ge\lfloor 2n/3\rfloor-1$, we have $2(n-k-2)\le k+1$.

Relabelling the two paths in each direction if necessary, suppose that
$I_1\le I_2$ and $I_3\le I_4$. All four lengths are at most $k$. If $I_1=I_2$,
the two first letters appended after $U$ both equal $V[k-I_1+1]$, a
contradiction. Similarly $I_3<I_4$. We may thus suppose $I_1<I_2$ and $I_3<I_4$.
For $h=I_1,I_2$, the suffix of length $k-h$ of $U$ is the prefix of
length $k-h$ of $V$. Consequently the prefix of length $k-I_1$ of $V$
has period $I_2-I_1$. Applying the same overlap relation to the paths from
$V$ to $U$ shows that the suffix of length $k-I_3$ of $V$ has period $I_4-I_3$.
Their intersection has length
\[
 k-I_1-I_3\ge (I_2-I_1)+(I_4-I_3)-1,
\]
since $I_2+I_4\le k+1$. By Fine--Wilf it has period $g=\gcd(I_2-I_1,I_4-I_3)$.
The intersection contains a full period of each of the prefix and the
suffix. Since $g$ divides both periods, its $g$-periodicity extends
throughout $V$. In particular $V[k-I_1+1]=V[k-I_2+1]$. These are precisely
the two letters appended after $U$, a contradiction.
\end{proof}

\begin{lemma}\label{typeI}
If $w^2$ contains a special factor of type I of length $k$, where $L-1\le k\le n-1$, then it can only contain one special factor of that length.   
\end{lemma}

\begin{proof}
If $w^2$ contains a special factor $v$ of type I, there are two different
paths from $v$ to itself in $\Gamma_{|v|}(w^2)$. To be precise, take the
edges at positions $i,\ldots,j-1$ for the first path and at positions
$j,\ldots,i+n-1$ for the second. Their lengths are $j-i$ and $n+i-j$.
By the definition of type I, both lengths are at most $|v|$.
A closed path of length $h\le |v|$ reads the factors of the periodic
word obtained by repeating its $h$ appended letters. Its support is
the small circuit of the primitive root of these letters. The path may
go around this circuit more than once. Denote the two small circuits by
$C_1,C_2$. They have different outgoing edges at $v$, and together
they contain all edges of the graph.

If another vertex $u$ were special, it would have an occurrence on
each of these two paths, with different right extensions, since each
small circuit has only one outgoing edge at each of its vertices.
The four positions are in the order $v,u,v,u$, contrary to
Lemma~\ref{interlaced-occurrences}. Finally, $v$ has exactly two
right extensions, one from each circuit.
\end{proof}

\begin{lemma}\label{typeII-1}
    For any $L-1\le k\le n-1$, no length-$k$ special factor of type II in $w^2$ can have more than $2$ right extensions.
\end{lemma}

\begin{proof}
Suppose that there exist a word $p$ of length $k$ and three distinct letters
$a,b,c$ such that $pa,pb,pc$ are all factors of $w^2$.
By periodicity and cyclically relabelling the three occurrences, we may take
their starting positions $i_a<i_b<i_c<i_a+n$ in $w^3$, with
$1\le i_a\le n$, so that $n+i_a-i_c$ is the largest of the three cyclic
distances. Put $h_1=i_b-i_a$ and $h_2=i_c-i_b$. Then
\[
 h_1+h_2\le \left\lfloor\frac{2n}{3}\right\rfloor\le k+1.
\]
Since $h_1,h_2\ge1$, both are at most $k$.
The paths from the first occurrence of $p$ to the second and from the second
to the third are closed paths of lengths $h_1,h_2$ in $\Gamma_{k}(w^2)$.
Repeating them gives two periodic words with the common prefix $p$ and with
different next letters $a,b$, respectively. However,
\[
 k\ge h_1+h_2-\gcd(h_1,h_2).
\]
By the Fine--Wilf theorem, this common prefix has period
$\gcd(h_1,h_2)$ and determines the same continuation in both periodic words,
contrary to $a\ne b$.
\end{proof}

\begin{lemma}\label{typeII-2}
    For any $L-1\le k\le n-1$, if there is no special factor of type I in $w^2$, then there are at most $2$ special factors of length $k$ of type II.
\end{lemma}

\begin{proof}
Suppose that there are three distinct length-$k$ special factors
$p_1,p_2,p_3$ of type II. For $i=1,2,3$, take occurrences at
$t^i_1<t^i_2$ with different right extensions and with
$d_i=t^i_2-t^i_1\le n-k-1$. Such occurrences exist by
Lemma~\ref{twotype} and the definition of type II. The word from
$t^i_1$ through $r_i=t^i_2+k-1$ has period $d_i$. Let $q_i$ be the
primitive root of its prefix of length $d_i$ and let $l_i=|q_i|$.
Then $l_i\mid d_i$ and this whole word agrees with the periodic word
$q_i^\omega$ in the corresponding phase. The letter at $r_i+1$
breaks this periodicity, since it differs from the letter at
$t^i_1+k$. In particular, the interval of length $k+l_i$ ending at
$r_i$ has period $l_i$ and cannot be extended by one letter to the right
with this period. Its first $l_i$ steps give the small circuit $C(q_i,k)$.

The three ends $r_i$ are distinct modulo $n$, since their length-$k$
suffixes are distinct. Relabel them in cyclic order and put
$r_4=r_1+n$, $l_4=l_1$. For $i=1,2,3$ we have
\[
 r_{i+1}-r_i\ge k-l_i+\gcd(l_i,l_{i+1})+1.
\]
Indeed, if the inequality failed, the two intervals ending at $r_i$
and $r_{i+1}$ would overlap in at least
$l_i+l_{i+1}-\gcd(l_i,l_{i+1})$ letters. Here $k\ge l_i,l_{i+1}$.
Fine--Wilf would then give the same periodic continuation at $r_i+1$,
a contradiction. This comparison also applies to two conjugate roots.

Summing gives
\[
 n\ge 3k-(l_1+l_2+l_3)+\sum_{i=1}^3\gcd(l_i,l_{i+1})+3.
\]
Since $l_i\le n-k-1$, it follows that $n\ge6k-3n+9$.
For $k\ge L-1$ this is impossible, except possibly for $n=3t+1$ and
$k=2t-1$. In that case $l_i\le t+1$ and the preceding sum requires
$l_1+l_2+l_3\ge3t+2$. At least two of the $l_i$ equal $t+1$, so the
sum of the three greatest common divisors is at least $t+3$.
Substitution gives $3t+1\ge4t$, impossible for $n\ge11$.
\end{proof}

\begin{proof}[of Proposition~\ref{prop:nb-of-right-extensions}]
    If $w^2$ has no length-$k$ special factor, then
\[
 |\fac_{k+1}(w^2)|-|\fac_{k}(w^2)|=0.
\]
In this case, all vertices in $\Gamma_{k}(w^2)$ have exactly one in-edge and one out-edge. Thus, it is an elementary circuit.

    If $w^2$ has only one length-$k$ special factor, then by Lemmas~\ref{typeI} and~\ref{typeII-1}, it has two distinct right extensions. Hence, $|\fac_{k+1}(w^2)|-|\fac_{k}(w^2)| = 1$. In this case, there is exactly one vertex having $2$ out-edges and one vertex having $2$ in-edges. All other vertices in $\Gamma_{k}(w^2)$ have exactly one in-edge and one out-edge. Thus, $\Gamma_{k}(w^2)$ contains two independent circuits.

    If $w^2$ has more than one length-$k$ special factor, then by Lemmas~\ref{typeI} and~\ref{typeII-2}, there are exactly two distinct special factors and both are of type II. Moreover, from Lemma~\ref{typeII-1}, both of them have two distinct right extensions. Hence, $|\fac_{k+1}(w^2)|-|\fac_{k}(w^2)| = 2$. Let $X,T$ be these two special factors. For each of them the
closed path between the two occurrences used above has length at most
$n-k-1<k$ and has a small circuit as its support. The small circuit
through $X$ cannot contain $T$. Otherwise an occurrence of $T$ on this
path and an occurrence of $T$ with a different right extension outside
the path give the cyclic order $X,T,X,T$. The latter occurrence is
outside because the path follows a single small circuit. This contradicts
Lemma~\ref{interlaced-occurrences}. Likewise the small circuit through
$T$ cannot contain $X$. The two circuits are distinct and have no common
vertex. Indeed, from a common vertex they would have to separate at a
common vertex with two outgoing edges, which could only be $X$ or $T$.
Their sizes are at most $n-k-1$, and $n-k-1\le k/2$ when $k\ge L$.
\end{proof}

\begin{proposition}\label{prop:reverse-close}
    If there is an integer $k$  such that $L-1\le k\le n-1$ and $\fac_{k+1}(w^2)$ is closed under reversal, then $w$ is a concatenation of two palindromes. 
\end{proposition}

This proposition will be proved using the following lemmas. To do so,
let us introduce some notation. In a given Rauzy graph, if $l$ is a
directed path taking the edges $p_1,p_2,\ldots,p_k$ consecutively,
define $\operatorname{Str}(l)=s_1s_2\cdots s_k$, where $s_i$ is the last
letter of $p_i$ for $1\le i\le k$. Recall that $w$ is a concatenation of two palindromes if and only if
$w$ and $w^R$ are conjugate; see also~\cite{LiSongSubmitted}.
Indeed, if $w=uv$ and $w^R=vu$, then $vu=v^Ru^R$, so comparison
of the first $|v|$ letters and of the last $|u|$ letters gives
$v=v^R$ and $u=u^R$. The converse follows from $(uv)^R=vu$
when $u,v$ are palindromes.

\begin{lemma}\label{onecircuit}
    If $|\fac_{k+1}(w^2)|-|\fac_{k}(w^2)| = 0$ for some $1 \le k \le n-1$ and $\fac_{k+1}(w^2)$ is closed under reversal, then $w$ is a concatenation of two palindromes. 
\end{lemma}

\begin{proof}
We will prove that $w$ and $w^R$ are conjugate. Every vertex of $\Gamma_{k}(w^2)$ has an outgoing edge, and the graph is strongly connected. Since the numbers of vertices and edges are equal, $\Gamma_{k}(w^2)$ is an elementary circuit. Since $\fac_{k+1}(w^2)$ is closed under reversal, we have $\Gamma_{k}(w^2)=\Gamma_{k}((w^R)^2)$. Moreover, both $w$ and $w^R$ are obtained by walking through all the edges of $\Gamma_{k}(w^2)$ along closed paths. Thus, there are $a_1,a_2\in\fac_{k}(w^2)$ and two closed paths $l_1,l_2$, based at $a_1,a_2$, respectively, such that
\[
    w=\operatorname{Str}(l_1),\qquad w^R=\operatorname{Str}(l_2).
\]
Since $\Gamma_{k}(w^2)$ is an elementary circuit and $w$ is primitive, there are exactly $|w|$ edges in the graph. Hence $\operatorname{Str}(l_1)$ and $\operatorname{Str}(l_2)$ are conjugate. By the preceding observation, $w$ is a concatenation of two palindromes.
\end{proof}

\begin{lemma}\label{twocircuit}
     If $|\fac_{k+1}(w^2)|-|\fac_{k}(w^2)| = 1$ for some $L-1\le k\le n-1$ and $\fac_{k+1}(w^2)$ is closed under reversal, then $w$ is a concatenation of two palindromes. 
\end{lemma}

\begin{proof}
In this case, we can also prove that $w$ and $w^R$ are conjugate. Indeed, there exists exactly one vertex $t$ in $\Gamma_{k}(w^2)$ with two distinct outgoing edges. Since the graph is strongly connected and every other vertex has one outgoing edge, there are exactly two nonempty paths $l_1,l_2$ from $t$ to $t$ with no internal occurrence of $t$. These paths are elementary circuits, and hence $\operatorname{Str}(l_1)$ and $\operatorname{Str}(l_2)$ are primitive. Put $h_i=|\operatorname{Str}(l_i)|$ for $i=1,2$, and suppose that $h_1\ge h_2$. Choose $1\le j\le n$ such that
\[
    t=w^2[j,j+k-1]=w^3[j,j+k-1].
\]
Since the chain
\[
    w^3[j,j+k-1],\ w^3[j+1,j+k],\ \ldots,\
    w^3[j+n,j+k+n-1]
\]
forms a closed path of length $n$ from $t$ to $t$, there are two nonnegative integers $r,s$ such that
\[
    rh_1+sh_2=n.
\]

Here we prove that $r=1$. First, $r,s\ge1$: otherwise, the first edge of one of the two return paths would not be traversed during this turn, although every edge of $\Gamma_{k}(w^2)$ occurs in one turn. Second, repeating the two return paths gives periodic words which agree on $t$ and differ at the next letter. If $r\ge2$, then $2h_1+h_2\le n$ and, since $h_1\ge h_2$,
\[
    h_1+h_2\le\left\lfloor\frac{2n}{3}\right\rfloor\le k+1.
\]
Thus $k\ge h_1+h_2-\gcd(h_1,h_2)$. By the Fine--Wilf theorem, the two periodic words have the same continuation after $t$, a contradiction.

Hence the word $w^3[j+k,j+k+n-1]$, which is a conjugate of $w$, is of the form
\[
    \operatorname{Str}(l_2)^{m_1}\operatorname{Str}(l_1)
    \operatorname{Str}(l_2)^{m_2}
\]
for some nonnegative integers $m_1,m_2$. Since $\fac_{k+1}(w^2)$ is closed under reversal, $\Gamma_{k}(w^2)=\Gamma_{k}((w^R)^2)$. By the same argument, a suitable conjugate of $w^R$ is of the same form, with exponents $m'_1,m'_2$. Moreover, since $|w|=|w^R|$, we have $m_1+m_2=m'_1+m'_2$. Hence $w$ and $w^R$ are conjugate. By the preceding observation, $w$ is a concatenation of two palindromes.
\end{proof}

In the following part, we will deal with the case
$|\fac_{k+1}(w^2)|-|\fac_{k}(w^2)|=2$. By
Proposition~\ref{prop:nb-of-right-extensions}, there are two disjoint
small circuits in $\Gamma_{k}(w^2)$. Let us denote them by $C_1,C_2$.
There exists exactly one vertex with two out-edges on each of $C_1,C_2$.
Let us denote them respectively by $X$ and $T$. On leaving $C_1$ at $X$,
the path is forced until it first meets one of the two circuits. It must
meet $C_2$, since a return to $C_1$ would make $C_2$ unreachable.
Similarly, on leaving $C_2$ at $T$, the path must reach $C_1$.
Let $Z$ and $Y$ be the respective vertices of entry. These paths have
disjoint interiors, since otherwise they would reach the same circuit
first. They account for every edge outside $C_1,C_2$, by strong connectivity.

\begin{figure}[htbp]
    \centering
    \resizebox{!}{0.2\textheight}{
    \begin{tikzpicture}[
        >=stealth,
        vertex/.style={
            circle,
            draw,
            minimum size=7mm,
            inner sep=0pt
        },
        edge/.style={
            ->,
            thick
        },
        omitted/.style={
            thick,
            densely dashed
        }
    ]

    %==================================================
    % Vertices
    %==================================================
    \node[vertex] (X) at (0,2.6) {$X$};
    \node[vertex] (Y) at (0,0)   {$Y$};

    \node[vertex] (Z) at (6,2.6) {$Z$};
    \node[vertex] (T) at (6,0)   {$T$};

    %==================================================
    % Direct edges X -> Z and T -> Y
    %==================================================
    \draw[edge]
        (X) -- node[above] {$l_1$} (Z);

    \draw[edge]
        (T) -- node[below] {$l_2$} (Y);

    %==================================================
    % Left-hand side
    %==================================================

    % Auxiliary points for p_1 : X -> ... -> Y
    \coordinate (p1a) at (-0.65,2.05);
    \coordinate (p1b) at (-0.75,0.55);

    % First actual edge
    \draw[edge] (X) -- (p1a);

    % Omitted intermediate edges
    \draw[omitted]
        (p1a)
        .. controls (-1.35,1.75) and (-1.35,0.85) ..
        (p1b);

    % Last actual edge
    \draw[edge] (p1b) -- (Y);

    % Auxiliary points for p_2 : Y -> ... -> X
    \coordinate (p2a) at (0.65,0.50);
    \coordinate (p2b) at (0.70,2.05);

    % First actual edge
    \draw[edge] (Y) -- (p2a);

    % Omitted intermediate edges
    \draw[omitted]
        (p2a)
        .. controls (1.25,0.85) and (1.25,1.75) ..
        (p2b);

    % Last actual edge
    \draw[edge] (p2b) -- (X);

    % Labels
    \node[left]  at (-1.25,1.30) {$p_1$};
    \node[right] at ( 1.15,1.30) {$p_2$};
    \node         at (0,1.30)     {$C_1$};

    %==================================================
    % Right-hand side
    %==================================================

    % Auxiliary points for q_1 : Z -> ... -> T
    \coordinate (q1a) at (5.35,2.05);
    \coordinate (q1b) at (5.30,0.55);

    % First actual edge
    \draw[edge] (Z) -- (q1a);

    % Omitted intermediate edges
    \draw[omitted]
        (q1a)
        .. controls (4.75,1.75) and (4.75,0.85) ..
        (q1b);

    % Last actual edge
    \draw[edge] (q1b) -- (T);

    % Auxiliary points for q_2 : T -> ... -> Z
    \coordinate (q2a) at (6.65,0.50);
    \coordinate (q2b) at (6.70,2.05);

    % First actual edge
    \draw[edge] (T) -- (q2a);

    % Omitted intermediate edges
    \draw[omitted]
        (q2a)
        .. controls (7.25,0.85) and (7.25,1.75) ..
        (q2b);

    % Last actual edge
    \draw[edge] (q2b) -- (Z);

    % Labels
    \node[left]  at (4.85,1.30) {$q_1$};
    \node[right] at (7.15,1.30) {$q_2$};
    \node         at (6,1.30)    {$C_2$};

    \end{tikzpicture}
    }
\caption{The two small circuits $C_1,C_2$ in $\Gamma_{k}(w^2)$.}
    \label{fig:two-small-circuits}
\end{figure}
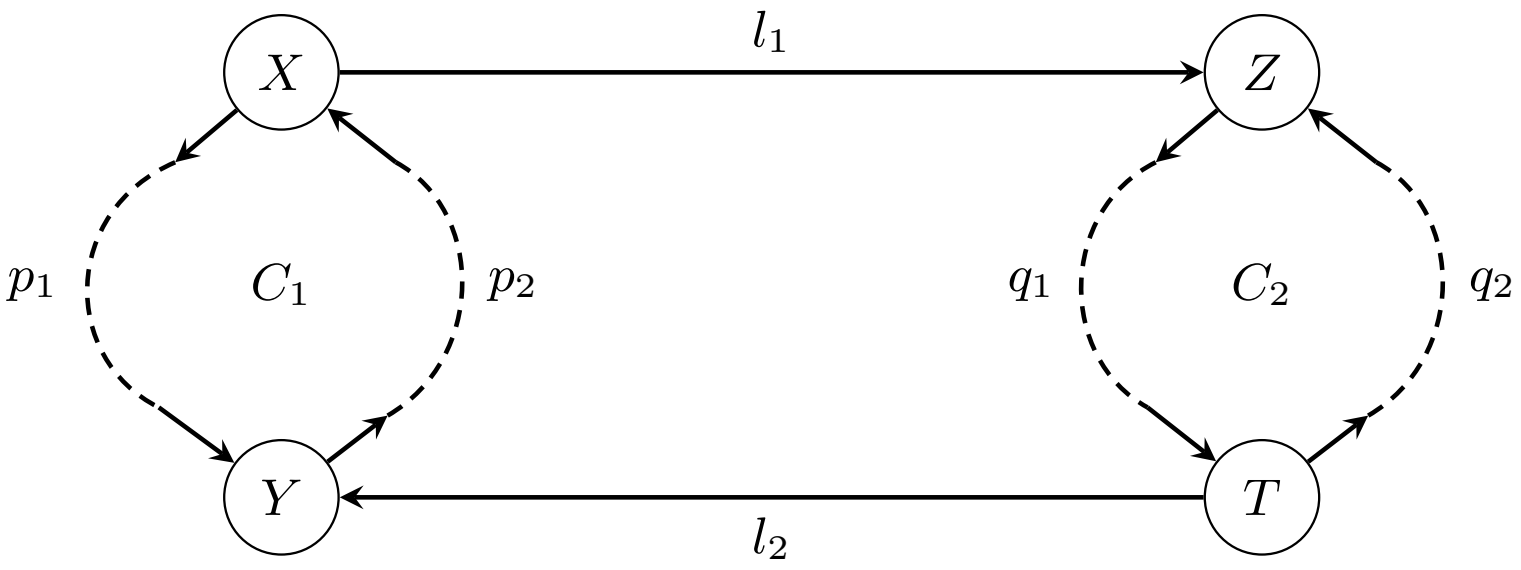

There is a path $l_1$ from $X$ to $Z$, a path $l_2$ from $T$ to $Y$,
a path $p_1$ from $X$ to $Y$, a path $p_2$ from $Y$ to $X$, a path
$q_1$ from $Z$ to $T$ and a path $q_2$ from $T$ to $Z$, as illustrated in Figure~\ref{fig:two-small-circuits}. If $X=Y$, take $p_1$ to be the whole circuit and $p_2$ the empty
path. If $Z=T$, take $q_2$ to be the whole circuit and $q_1$ the empty path.

To simplify the notation, let $P_i=\operatorname{Str}(p_i)$, $Q_i=\operatorname{Str}(q_i)$ and $L_i=\operatorname{Str}(l_i)$, for $i=1,2$.

\begin{lemma} \label{threecircuits}
If $|\fac_{k+1}(w^2)|-|\fac_{k}(w^2)| = 2$ for some $L-1\le k\le n-1$ and $\fac_{k+1}(w^2)$ is closed under reversal, then $w$ and $w^R$ are conjugate. Consequently, $w$ is a concatenation of two palindromes. 
\end{lemma}

\begin{proof}
Since $\fac_{k+1}(w^2)$ is closed under reversal, both $w$ and $w^R$ read closed paths traversing every edge of $\Gamma_{k}(w^2)$. Let $w'$ and $w''$ be their respective conjugates read from $X$ with $p_1$ as the first path. Thus $w'$ and $w''$ are both concatenations of the words $P_1,P_2,Q_1,Q_2,L_1,L_2$. Moreover, each traversal of $p_1$ is followed by $p_2$, and each traversal of $q_2$ is followed by $q_1$. For $j\in\{w',w''\}$, let $\operatorname{Occur}(P_1,j)$ and $\operatorname{Occur}(Q_2,j)$ denote the numbers of traversals of $p_1$ and $q_2$ on the corresponding path. In particular, both counts are positive. Without loss of generality, suppose that
\[
    |P_1|+|P_2|=|C_1|\le |C_2|=|Q_1|+|Q_2|.
\]

We first prove that $l_1$ and $l_2$ are each traversed exactly once. Their numbers of traversals are equal, since they connect the two circuits in opposite directions. Suppose that there are at least two visits to each circuit in one turn, counting a visit from entry until exit. Choose an occurrence of $X$ taking $p_1$ in one visit to $C_1$ and an occurrence of $X$ taking $l_1$ in a different visit. Each of the two open arcs between these occurrences contains an entire visit to $C_2$, and hence an occurrence of $T$ taking $l_2$. One of the two arcs also contains an occurrence of $T$ taking $q_2$. Choose this occurrence and the exit from $T$ in the other arc. The resulting cyclic order $X,T,X,T$ contradicts Lemma~\ref{interlaced-occurrences}, applied to $j$. The lemma applies to either word $j$, since it is primitive and has length $n$.

We next affirm that, for any $j\in\{w',w''\}$,
\[
    \operatorname{Occur}(P_1,j)=1
    \quad\hbox{or}\quad
    \operatorname{Occur}(Q_2,j)=1.
\]
Indeed, if both counts were at least $2$, the corresponding closed path would go around each of $C_1,C_2$ at least twice. Thus
\[
    2|C_1|+2|C_2|+|L_1|+|L_2|\le n.
\]
On the other hand, the length-$k$ suffix of $XL_1$ is $Z$. If $|L_1|<k$, the suffix of $X$ of length $k-|L_1|$ is a prefix of $Z$. This common factor has periods $|C_1|$ and $|C_2|$. The two periodic words obtained by going around $C_1,C_2$ have different primitive-root conjugacy classes, since the circuits are vertex-disjoint. Hence the Fine--Wilf theorem gives
\[
    k-|L_1|\le |C_1|+|C_2|.
\]
This inequality is immediate if $|L_1|\ge k$. Similarly, the length-$k$ suffix of $TL_2$ is $Y$, and the same argument gives
\[
    k-|L_2|\le |C_1|+|C_2|.
\]
These three inequalities give
\[
    n<2k\le2|C_1|+2|C_2|+|L_1|+|L_2|\le n,
\]
a contradiction.

The preceding overlap inequalities also show that $\operatorname{Occur}(Q_2,j)\le2$ for all $j\in\{w',w''\}$. Indeed, if $\operatorname{Occur}(Q_2,j)\ge3$, then
\[
\begin{aligned}
    n<2k
    &\le2|C_1|+2|C_2|+|L_1|+|L_2|\\
    &\le |C_1|+3|C_2|+|L_1|+|L_2|\le n,
\end{aligned}
\]
again a contradiction.

Here we prove that
\[
\begin{aligned}
    \operatorname{Occur}(P_1,w')&=\operatorname{Occur}(P_1,w''),\\
    \operatorname{Occur}(Q_2,w')&=\operatorname{Occur}(Q_2,w'').
\end{aligned}
\]
Indeed, since each connecting path is traversed once, we have
\[
\begin{aligned}
    |w|=|w'|
    &=\operatorname{Occur}(P_1,w')|C_1|
      +\operatorname{Occur}(Q_2,w')|C_2|\\
    &\qquad+|L_1|+|L_2|+|P_2|+|Q_1|,\\
    |w^R|=|w''|
    &=\operatorname{Occur}(P_1,w'')|C_1|
      +\operatorname{Occur}(Q_2,w'')|C_2|\\
    &\qquad+|L_1|+|L_2|+|P_2|+|Q_1|.
\end{aligned}
\]
The additional paths $p_2,q_1$ run from the two entries to the corresponding outgoing vertices. Thus equality of the first counts is equivalent to equality of the second counts. Suppose that these counts differ. Without loss of generality, suppose that
\[
    \operatorname{Occur}(Q_2,w')>
    \operatorname{Occur}(Q_2,w'').
\]
Since both counts are positive and at most $2$, it follows that
\[
    \operatorname{Occur}(Q_2,w')=2,\qquad
    \operatorname{Occur}(Q_2,w'')=1.
\]
The preceding alternative then gives
\[
    \operatorname{Occur}(P_1,w')=1,\qquad
    \operatorname{Occur}(P_1,w'')=t>1.
\]
Since $|w|=|w^R|$, we have
\[
    \bigl(\operatorname{Occur}(Q_2,w')-1\bigr)|C_2|
    =\bigl(\operatorname{Occur}(P_1,w'')-1\bigr)|C_1|,
\]
and consequently
\[
    |C_2|=(t-1)|C_1|.
\]
Thus $|C_2|$ is a multiple of $|C_1|$. Applying the Fine--Wilf theorem to the same overlap between $X$ and $Z$, now with this divisibility, gives
\[
    k-|L_1|
    \le |C_1|+|C_2|-\gcd(|C_1|,|C_2|)
    =|C_2|.
\]
As before, the inequality is immediate if $|L_1|\ge k$. Similarly, the overlap between $T$ and $Y$ gives
\[
    k-|L_2|\le |C_2|.
\]
Summing these two inequalities yields
\[
    n<2k\le |L_1|+|L_2|+2|C_2|\le |w|=n,
\]
a contradiction. The two traversal counts are therefore equal for $w',w''$.

Now, if
\[
\begin{aligned}
    \operatorname{Occur}(P_1,w')&=\operatorname{Occur}(P_1,w'')=t,\\
    \operatorname{Occur}(Q_2,w')&=\operatorname{Occur}(Q_2,w'')=1,
\end{aligned}
\]
then both $w'$ and $w''$ are of the form
\[
    (P_1P_2)^aL_1Q_1Q_2Q_1L_2(P_2P_1)^bP_2
\]
for nonnegative integers $a,b$ with $a+b=t$. Thus $w'$ and $w''$ are conjugate. If
\[
\begin{aligned}
    \operatorname{Occur}(P_1,w')&=\operatorname{Occur}(P_1,w'')=1,\\
    \operatorname{Occur}(Q_2,w')&=\operatorname{Occur}(Q_2,w'')=2,
\end{aligned}
\]
then
\[
    w'=w''=P_1P_2L_1(Q_1Q_2)^2Q_1L_2P_2.
\]
In all cases $w'$ and $w''$ are conjugate, and so are $w$ and $w^R$. Hence $w$ is a concatenation of two palindromes.
\end{proof}

By Proposition~\ref{prop:nb-of-right-extensions} the three cases
exhaust all possibilities. Lemmas~\ref{onecircuit}, \ref{twocircuit}
and~\ref{threecircuits} therefore prove Proposition~\ref{prop:reverse-close}.

Now, we can state and prove the main result of this section.

\begin{theorem}\label{pal-in-cyclic}
Let $w$ be a finite word of length $n\ge11$. Then
\[
 \Pal([w])\le\left\lfloor\frac{5n}{3}\right\rfloor-2.
\]
For every $n\ge11$, equality is attained by a binary word.
\end{theorem}

\begin{proof}
If $w$ is not primitive, then the upper bound follows from Lemma~\ref{non-primitive},
since $\lfloor3n/2\rfloor\le\lfloor5n/3\rfloor-2$ for $n\ge12$
and both sides equal $16$ for $n=11$.

Now we suppose that $w$ is primitive. If there is an integer $k$ such
that $L-1\le k\le n-1$ and $\fac_{k+1}(w^2)$ is closed under reversal,
then $\Pal([w])\le\lfloor3n/2\rfloor$ by
Proposition~\ref{prop:reverse-close} and Lemma~\ref{lem:pal-in-double-pal}.

Now assume that for all integers $L-1\le k\le n-1$,
$\fac_{k+1}(w^2)$ is not closed under reversal. For $1\le k\le n-1$,
one turn around $[w]$ projects under $\pi_k$ to a closed chain visiting
every edge of $K_k(w^2)$. By Section~\ref{sec:reflective}, $K_k(w^2)$
is connected as an undirected graph, and its loops are in bijection
with the palindromes of length $k+1$ in $[w]$.

For $k\ge L-1$, choose an edge $e$ of $\Gamma_{k}(w^2)$ with
$e^R\notin\fac_{k+1}(w^2)$. Its reflection class is not a loop.
In the projected closed chain every traversal of this class has the
same direction, since only $e$ occurs. The vector of the chain thus
has a nonzero coordinate on this edge and is independent of all the
loop vectors. Consequently the number of loops at each of these
indices is at most $|\fac^R_{k+1}(w^2)|-|\fac^R_k(w^2)|$.
At the other indices the cyclomatic bound has one additional unit.
Counting the single letters separately gives
\[
\begin{aligned}
 \Pal([w])
 &\le |\fac^R_1(w^2)|
 +\sum_{i=1}^{L-2} (|\fac^R_{i+1}(w^2)|-|\fac^R_i(w^2)|+1)\\
 &\qquad+\sum_{i=L-1}^{n-1} (|\fac^R_{i+1}(w^2)|-|\fac^R_i(w^2)|)\\
 &=|\fac^R_n(w^2)|+L-2\\
 &\le n+\lfloor 2n/3\rfloor-2=\lfloor5n/3\rfloor-2.
\end{aligned}
\]
This proves the upper bound in all cases.

To prove sharpness, consider the family in~\cite[Lemma~6 and
open question~(2)]{SimpsonCircular}. Let $a,b$ be distinct letters,
let $1\le x<y<z$, and put $w=a^xba^yba^zb$. Thus $n=x+y+z+3$.
There are $z$ nonempty palindromes without a $b$. Those with one $b$
are $a^iba^i$ for $0\le i\le y$, since the two longest runs of $a$'s
meet at a $b$. Those with two $b$'s are $a^iba^hba^i$ for
$h\in\{x,y,z\}$. The largest possible $i$ is the smaller of the other
two run lengths, giving $y+1$, $x+1$ and $x+1$ palindromes,
respectively. Each of these words occurs within one turn. A palindrome
with three $b$'s would have two equal gaps between them. The three
gaps are distinct, and a circular factor contains at most three $b$'s.
Hence
\[
 \Pal([w])=z+2y+2x+4=2n-z-2.
\]
For $n=3t+s\ge11$ with $s\in\{0,1,2\}$, choose
\[
 (x,y,z)=
 \begin{cases}
 (t-2,t-1,t),&s=0,\\
 (t-2,t-1,t+1),&s=1,\\
 (t-2,t,t+1),&s=2.
 \end{cases}
\]
In each case $z=\lceil n/3\rceil$. Thus
$\Pal([w])=2n-\lceil n/3\rceil-2=\lfloor5n/3\rfloor-2$.
In particular, the value $5n/3-2$ is attained when $3\mid n$.
\end{proof}


\begin{thebibliography}{99}

\bibitem{Reflection}
Allouche, J.-P., Campbell, J.M., Li, S., Shallit, J., Stipulanti, M.:
The reflection complexity of sequences over finite alphabets.
Theory of Computing Systems \textbf{69}, 31 (2025).

\bibitem{Berge}
Berge, C.:
The Theory of Graphs and Its Applications.
Greenwood Press (1982).

\bibitem{BrlekLiWords2023}
Brlek, S., Li, S.:
On the number of distinct squares in finite sequences: Some old and new results.
In: Frid, A., Merca\c{s}, R. (eds.) Combinatorics on Words:
14th International Conference, WORDS 2023, Ume\aa, Sweden,
June 12--16, 2023, Proceedings.
Lecture Notes in Computer Science, vol.~13899, pp.~35--44.
Springer, Cham (2023).

\bibitem{BL25}
Brlek, S., Li, S.:
On the number of squares in a finite word.
Combinatorial Theory \textbf{5}(1), Article~3 (2025).

\bibitem{Deza}
Deza, A., Franek, F., Thierry, A.:
How many double squares can a string contain?
Discrete Applied Mathematics \textbf{180}, 52--69 (2015).

\bibitem{Droubay}
Droubay, X., Justin, J., Pirillo, G.:
Episturmian words and some constructions of de Luca and Rauzy.
Theoretical Computer Science \textbf{255}(1--2), 539--553 (2001).

\bibitem{FW65}
Fine, N.J., Wilf, H.S.:
Uniqueness theorems for periodic functions.
Proceedings of the American Mathematical Society
\textbf{16}(1), 109--114 (1965).

\bibitem{FraenkelSimpson}
Fraenkel, A.S., Simpson, J.:
How many squares can a string contain?
Journal of Combinatorial Theory, Series A \textbf{82}(1), 112--120 (1998).

\bibitem{Ilie}
Ilie, L.:
A note on the number of squares in a word.
Theoretical Computer Science \textbf{380}(3), 373--376 (2007).

\bibitem{Lam}
Lam, N.H.:
On the number of squares in a string.
AdvOL-Report~2 (2013).

\bibitem{LiPachockiRadoszewski}
Li, S., Pachocki, J., Radoszewski, J.:
A note on the maximum number of $k$-powers in a finite word.
The Electronic Journal of Combinatorics \textbf{31}(3), P3.14 (2024).

\bibitem{LiSongSubmitted}
Li, S., Song, Y.:
A Graph-Theoretic Method for Pattern-Counting Problems in Words.
Submitted manuscript.

\bibitem{LothaireApplied}
Lothaire, M.:
Applied Combinatorics on Words.
Cambridge University Press, Cambridge (2005).

\bibitem{SimpsonCircular}
Simpson, J.:
Palindromes in circular words.
Theoretical Computer Science \textbf{550}, 66--78 (2014).
\url{https://doi.org/10.1016/j.tcs.2014.07.012}.

\bibitem{Thierry}
Thierry, A.:
A proof that a word of length $n$ has less than $1.5n$ distinct squares (2020).
\url{https://arxiv.org/abs/2001.02996}

\bibitem{LiLie}
Li, S.:
A note on the Lie complexity and beyond.
Theoretical Computer Science \textbf{986}, 114343 (2024).
\url{https://doi.org/10.1016/j.tcs.2023.114343}
Preprint: arXiv:2207.05859 (2022).

\bibitem{Lothaire}
Lothaire, M.:
Combinatorics on Words.
Cambridge University Press, Cambridge (1997).

\end{thebibliography}
\end{document}